\documentclass[11pt]{article}

\usepackage{amscd,amsmath, amssymb, fancyhdr, epsfig, color, tocloft, mathtools}
\usepackage{dutchcal, extarrows}

\newcommand\blfootnote[1]{%
	\begingroup
	\renewcommand\thefootnote{}%
	\footnotetext{#1}%
	\addtocounter{footnote}{-1}%
	\endgroup
}

\usepackage[backref=page]{hyperref}
\renewcommand*{\backrefalt}[4]{%
	\ifcase #1 (Not cited.)%
	\or        (Cited on page~#2.)%
	\else      (Cited on pages~#2.)%
	\fi}

\hypersetup{
	colorlinks   = true,
	citecolor    = magenta,
	linkcolor    = blue,
	urlcolor     = magenta	
}

\newcommand{\version}{version 1.0,\ \ Nov. 10, 2026}
\makeatletter
\def\x@arrow{\DOTSB\Relbar}
\def\xlongequalsignfill@{\arrowfill@\x@arrow\Relbar\x@arrow}
\providecommand{\xlongequal}[2][]{%
	\ext@arrow 0099\xlongequalsignfill@{#1}{#2}}
\def\xlongrightarrowfill@{\arrowfill@\relbar\relbar\longrightarrow}
\makeatother

\numberwithin{equation}{section}

\def\eqref#1{(\ref{#1})}
\newcommand{\goth}{\mathfrak}

\newcommand{\C}{{\mathbb C}}
\newcommand{\R}{{\mathbb R}}

\def\1{\sqrt{-1}\:}
\newcommand{\restrict}[1]{{\left|_{{\phantom{|}\!\!}_{#1}}\right.}}
\newcommand{\cntrct}                
{\hspace{2pt}\raisebox{1pt}{\text{$\lrcorner$}}\hspace{2pt}}
\newcommand{\arrow}{{\:\longrightarrow\:}}

\renewcommand{\bar}{\overline}
\renewcommand{\phi}{\varphi}
\renewcommand{\epsilon}{\varepsilon}
\renewcommand{\geq}{\geqslant}
\renewcommand{\leq}{\leqslant}

\newcommand{\End}{\operatorname{End}}
\newcommand{\Tot}{\operatorname{Tot}}
\newcommand{\Id}{\operatorname{Id}}

\newcommand{\Vol}{\operatorname{Vol}}

\newcommand{\Diff}{\operatorname{Diff}}

\newcommand{\codim}{\operatorname{codim}}

\newcommand{\rk}{\operatorname{rk}}
\newcommand{\Lie}{\operatorname{Lie}}

\newcommand{\diam}{{\operatorname{diam}}}

\newcounter{Mycounter}[section]
\newcounter{lemma}[section]
\newcounter{claim}[section]
\renewcommand{\theclaim}{{Claim \thesection.\arabic{claim}}}
\newcommand{\claim}{%
	\setcounter{claim}{\value{Mycounter}}
	\refstepcounter{claim}
\stepcounter{Mycounter}
	{\noindent \bf \theclaim:\ }}

\newcounter{sublemma}[section]
\newcounter{corollary}[section]
\renewcommand{\thecorollary}{{Corollary \thesection.\arabic{corollary}}}
\newcommand{\corollary}{%
	\setcounter{corollary}{\value{Mycounter}}
	\refstepcounter{corollary}
	\stepcounter{Mycounter}
	{\noindent \bf \thecorollary:\ }}

\newcounter{theorem}[section]
\renewcommand{\thetheorem}{{Theorem \thesection.\arabic{theorem}}}
\newcommand{\theorem}{%
	\setcounter{theorem}{\value{Mycounter}}
	\refstepcounter{theorem}
	\stepcounter{Mycounter}
	{\noindent \bf \thetheorem:\ }}

\newcounter{conjecture}[section]
\newcounter{proposition}[section]
\renewcommand{\theproposition} {{Proposition \thesection.\arabic{proposition}}}
\newcommand{\proposition}{%
	\setcounter{proposition}{\value{Mycounter}}
	\refstepcounter{proposition}
	\stepcounter{Mycounter}
	{\noindent \bf \theproposition:\ }}

\newcounter{definition}[section]
\renewcommand{\thedefinition} {{Definition~\thesection.\arabic{definition}}}
\newcommand{\definition}{%
	\setcounter{definition}{\value{Mycounter}}
	\refstepcounter{definition}
	\stepcounter{Mycounter}
	{\noindent \bf \thedefinition:\ }}

\newcounter{example}[section]
\renewcommand{\theexample}{{Example \thesection.\arabic{example}}}
\newcommand{\example}{%
	\setcounter{example}{\value{Mycounter}}
	\refstepcounter{example}
	\stepcounter{Mycounter}
	{\noindent \bf \theexample:\ }}

\newcounter{remark}[section]
\renewcommand{\theremark}{{Remark \thesection.\arabic{remark}}}
\newcommand{\remark}{%
	\setcounter{remark}{\value{Mycounter}}
	\refstepcounter{remark}
	\stepcounter{Mycounter}
	{\noindent \bf \theremark:\ }}

\newcounter{problem}[section]
\newcounter{question}[section]
\makeatletter

\@addtoreset{equation}{section}
\@addtoreset{footnote}{section}
\makeatother

\def\blacksquare{\hbox{\vrule width 5pt height 5pt depth 0pt}}
\def\endproof{\blacksquare}

\newcommand{\proof}{{\bf Proof: \ }}
\newcommand{\pstep}{{\bf Proof. Step 1: \ }}

\begin{document}
	
\begin{center}
{\Large\bf Sasakian structures on non-compact CR manifolds}\\[5mm]

{\large
Liviu Ornea,   
Misha Verbitsky\\[4mm]
}

\end{center}

\hfill

{\small
\hspace{0.15\linewidth}
\begin{minipage}[t]{0.7\linewidth}
{\bf Abstract:} \\
We introduce a new definition of Sasakian manifolds:
a Sasakian manifold is a strictly pseudoconvex CR manifold
equipped with a CR-holomorphic vector field transversal
to the CR distribution. We prove that this definition is
equivalent to the standard ones (even for non-compact manifolds). 
We study the K\"ahler cones over Sasakian manifolds
which have isomorphic CR structures. We show that these
cones are biholomorphic and symplectically diffeomorphic,
but not always isomorphic as K\"ahler manifolds.
\end{minipage} 
}

\tableofcontents


\section{Introduction}


\subsection{Different facets of Sasakian geometry}

This paper assumes basic knowledge of Sasakian
geometry; the bible of the whole field is
still \cite{_Boyer_Galicki_}, and we always
use it as our main reference.

The catchphrase that everybody uses is ``Sasakian
geometry is the odd-dimensional counterpart of K\"ahler
geometry''. This is similar to contact geometry
being the odd-dimensional counterpart of symplectic
geometry. Indeed, one often defines a contact
structure on a manifold $S$ as an invariant symplectic structure
on its cone $C(S)$ (\ref{_contact_via_cone_Remark_}).
Similarly, one defines a Sasakian structure on $S$
as an invariant K\"ahler structure on $C(S)$
(\ref{_Sasakian_Definition_}). 

This is a nice definition, but it has major drawbacks.
The original definition of Sasakian manifolds, 
due to Sasaki (see e.g. \cite{_Blair:book_}), is tensorial, notation-heavy,
and hard to digest for a beginner. However, one studies
the Sasakian manifolds using the structure tensors, 
which are difficult to reconstruct from the tensor-free
definition. In addition to a good grasp of K\"ahler
geometry, one needs to be familiar with the basic notions
of contact geometry to obtain these tensors from
the K\"ahler structure on the cone. This is
why the tensor-free definition was not used
in the Japanese school of Sasakian geometry
(apparently Sasaki knew this definition, but
considered it not important).

In \cite{_OV:Sasaki_on_CR_} we attempted to give
another definition, which (at that moment) worked
only for compact Sasakian manifolds of real
dimension $\geq 5$. In the present paper, we show 
that this alternative definition is equivalent
to the classical one in full generality. Its
advantage is that the structure tensors, originally due
to Sasaki, are easier to express.

\hfill

Among several definitions of complex manifolds,
the differential geometers prefer the one which
is due to Andr\'e Weil (\cite{_Jackson:Nirenberg_}), but its equivalence
to the standard one was obtained only 
later by Newlander-Nirenberg.

\hfill

\definition
{\bf A complex structure}
on a manifold $M$ is an endomorphism
of the tangent bundle $I \in \End(TM)$
which satisfies $I^2=-\Id_{TM}$, such that
$[T^{1,0}M, T^{1,0}M]\subset T^{1,0}M$,
where $T^{1,0}M\subset TM\otimes_\R \C$
is the $\1$-eigenspace of $I$.

\hfill

In this paper we propose a similar definition
of Sasakian manifolds: not explicitly tensorial,
but based on special properties of geometric structures.

\hfill

Presently we are interested in a generalization of this
notion, called {\bf a CR structure} (from 
Cauchy-Riemann).\footnote{The term originates 
in \cite{_Greenfield:CR_}, but the notion is probably 
due to Poincar\'e, \cite{_Poincare:CR_}; see more
about its history below.}
A CR structure on a manifold $M$ is a
sub-bundle $B\subset TM$ together with 
an endomorphism $I \in \End(B)$
satisfying $I^2=-\Id_{B}$, such that
$[B^{1,0}, B^{1,0}]\subset B^{1,0}$.

Unlike complex structures, CR structures
possess a great deal of internal rigidity.
For example, a general CR structure $(B,I)\subset TM$
with $\codim_\R B=1$ has no local automorphisms
(\cite{_Stanton:no_auth_}). This can be
explained by considering the Frobenius
form $\Phi:\; \Lambda^2 B \to TM/B$ 
(\ref{_contact_distribution_Definition_}).
Since $\Phi$ vanishes on $B^{1,0}$,
it has Hodge type (1,1), that is,
defines a symmetric pseudo-Hermitian
pairing on $(B,I)$, called {\bf the Levi form}.
The signature of the Levi form is of 
great importance for the geometry
of a CR manifold.

A CR manifold is called {\bf strictly pseudoconvex}
if its Levi form is positive definite. This notion
was actually the main reason why CR geometry exists now.
It originates in the works of Eugenio E. Levi (1910, 1911),
who studied hypersurfaces in $\C^n$. Clearly, a smooth
real hypersurface $S\subset M$ in a complex manifold
$(M,I)$ is equipped with a natural CR structure
$(TS\cap I(TS), I)$, with $TS\cap I(TS)\subset TS$
a sub-bundle of codimension 1. Since his work,
hypersurfaces in $\C^n$ became one of the central
subjects in complex analysis, and his conjecture,
known now as the Levi problem - one of the central
conjectures of complex analysis.

In modern language, Levi problem asks
whether a domain in $\C^n$ with strictly pseudoconvex
boundary is Stein. It was solved in the affirmative
by Oka in 1942 for $\C^2$, by Oka in 1953, and 
independently by Bremermann and Norguet in
1954. In 1958, Grauert generalized this solution
to abstract complex manifolds, proving that
any compact complex manifold with strictly
pseudoconvex boundary is holomorphically convex
(that is, admits a proper holomorphic
map to a Stein variety).

The geometric approach to CR manifolds starts with
\'Elie Cartan, who was interested in the local equivalence
of CR structures on hypersurfaces (he called them
pseudo-conformal structures). Interestingly
enough, the definition of holomorphic convexity
originates in the paper of his son Henri Cartan,
joint with Peter Thullen (1932).

For a long time these two subjects developed in parallel.
The complex analytic side of the theory, which started
with Levi and Henri Cartan, had no interactions
with the differential geometry of \'Elie Cartan until
1960-ies, when N. Tanaka connected the two
sides together (\cite{_Tanaka:1962_}). 
However, in late 1950s and early 1960s
the differential equations which originated in
complex analysis revolutionised the subject.
In 1965, J. Kohn and H. Rossi formalized the
approach pioneered by H. Lewy and defined
the ``tangential Cauchy-Riemann operator",
now known as the CR Dolbeault differential
(\cite{_Kohn_Rossi_}). For a strictly pseudoconvex
CR hypersurface $S$ in $\C^n$, the CR holomorphic
functions obtained this way can be locally extended
to holomorphic functions defined in an open
set which has $S$ as a boundary
(\cite{_Lewy:long_title_}).

Later this approach allowed Andreotti-Siu and
Rossi (\cite{_Andreotti_Siu:pseudoconcave_,_Rossi:pseudo-convex_})
to explicitly reconstruct a Stein variety
from its boundary equipped with a strictly
pseudoconvex CR structure.

{\bf The CR holomorphic functions} on a CR manifold
$(S, B, I)$ are complex-valued functions
$f\in C^\infty_\C S$ which satisfy
$df\restrict {B^{0,1}}=0$\footnote{The map $f\mapsto df\restrict {B^{0,1}}$
is called the CR Dolbeault operator; it takes values in $\Lambda^{0,1}(B)$.}
(this is a form of the Cauchy-Riemann equation). 
The Stein variety $M_S$ attached
to a compact strictly pseudoconvex CR manifold
$S$, $\dim_\R S> 3$, is
the complex analytic spectrum of the ring of
CR-holomorphic functions on $S$ (in dimension 3 this
result is known to be false). This variety has
isolated singularities, and its boundary is
naturally CR-isomorphic to $(S, B, I)$. 

A {\bf CR-holomorphic vector field} on a CR manifold is
a vector field whose flow preserves the CR structure.
From the construction of Andreotti-Siu and
Rossi it is apparent that the action of
this vector field extends to
a flow of holomorphic diffeomorphisms
on the Stein variety $M_S$.

These arguments are highly relevant for
Sasakian geometry. Let $C(S)=S \times \R^{>0}$ be the cone
over a  Sasakian manifold, $I$ its complex structure and $v$ the parameter on
$\R^{>0}$. It is not hard to see that the function
$(m, v) \mapsto v^2$ is strictly plurisubharmonic,
and its level sets are strictly pseudoconvex
(\cite[Claim 6.41]{_OV_book_}).
The Reeb field $I\left(v \frac d{dv}\right)$ is by construction
holomorphic and Killing, hence CR holomorphic;
indeed, the corresponding flow preserves the
CR structure on a Sasakian manifold.

This Reeb action comes from the contact geometry of
$S$.
Throughout this paper, {\bf a contact manifold}
 (\ref{_Reeb_Definition_})
means a manifold $M$ equipped with a codimension 1,
co-oriented sub-bundle $B$ such that the Frobenius
form $\Lambda^2 B \to TM/B$ is non-degenerate.
A {\bf contact vector field} is a vector field
whose flow preserves $B\subset TM$,
and {\bf a contact form} is a nowhere vanishing
1-form $\eta\in \Lambda^1M$ such that
$\ker \eta=B\subset TM$. The Reeb field
is a vector field $\xi \in \ker d\eta$
such that $i_\xi \eta=1$. The Reeb
field is uniquely determined by $\eta$.
As follows from \ref{_contact_defined_by_Reeb_Remark_},
the converse is also true:
every contact vector field $\xi$ transversal
to $B$ is a Reeb field of a unique contact 1-form.

In \cite[Theorem 1.2, Theorem 6.4]{_OV:Sasaki_on_CR_}, we proved a Sasakian
version of this observation. Using the  Andreotti-Siu and
Rossi theorem, we proved that any
compact, strictly pseudoconvex CR manifold
$(S, B, I)$, $\dim_\R S>3$, admits a Sasakian
structure, provided that there exists a CR-holomorphic
vector field $\xi$ transversal to $B$.
Moreover, for each CR-holomorphic vector field $\xi$
compatible with the orientation on $TM/B$, there exists
a unique Sasakian structure on $M$ such that $\xi$
is its Reeb field.

In the literature, this theorem recurrently appears 
in different disguises, usually inspired by 
\cite{_Martelli_Sparks_Yau:volume_}
(\cite[Lemma 6.4]{_BGS:canonical_}, \cite[Lemma 2.2]{_He_Sun_},
\cite[Corollary 2.15]{_ACL:stability_}).

In the present paper we give an elementary and self-contained 
proof of this result, avoiding the use of complex analysis;
this proof is valid in any dimension, and does not need compactness.

This leads to the following definition of Sasakian manifolds,
which is equivalent to the standard one by
\ref{_pseudoconvex_gives_Sasakian_}.

\hfill

\definition\label{_Sasakian_via_CR_Definition_}
A Sasakian manifold is a
strictly pseudoconvex CR manifold
 $(S, B, I)$, equipped with
 a CR-holomorphic vector field, transversal
 to $B$ and compatible with its co-orientation.

\subsection{Main results}

In this section, we list the main results of this paper.
The first is the one we already mentioned: an equivalence
of two definitions. 

\hfill

\theorem
Let $(M, B, I)$ be a strictly pseudoconvex CR-manifold, with 
$\dim_\R M >3$, admitting a CR-holomorphic vector field $X$ 
which is transversal to $B$ and 
positive with respect to the co-orientation on
$(M,B)$. Then $M$ admits a unique Sasakian structure
inducing the CR structure $I$ on $B$ 
such that $X$ is its Reeb field.

\proof \ref{_pseudoconvex_gives_Sasakian_}. \endproof

\hfill

The next theorem is implicit in 
\cite{_OV:Sasaki_on_CR_}, but it is not stated there.
Let us call two Sasakian manifolds $S$ and $S'$ {\bf CR equivalent}
if they are obtained from the same CR manifold
by taking different Reeb fields as above. 

Let us denote the subsets of the cone bounded by
$S\times \{1\}$ and $S'\times \{1\}$  by $C_1(S)$ and $C_1(S')$.
By Rossi and Andreotti-Siu, the manifolds
$C_1(S)$  and $C_1(S')$ (obtained as Stein spectra
of the ring of CR-holomorphic functions) are biholomorphic
when $S$ is a compact Sasakian manifold CR equivalent to
$S'$ and $\dim_\R S>3$.
From this it is possible to infer that the cones are biholomorphic,
though this conclusion is not immediate.

In the present paper we give a proof that is
independent from Rossi and Andreotti-Siu.

\hfill

\theorem\label{_cones_biho_intro_Theorem_}
Let $(M,B,I)$ be a strictly pseudoconvex compact CR manifold, and
$R_1$, $R_2$ vector fields which are transversal to $B$,
positively oriented 
and CR-holomorphic. Consider the corresponding Sasakian
structures on $M$, and let $I_1, I_2$ be the complex structure
operators on its Riemannian cone $C(M)$. 
Then the complex manifolds
$(C(M), I_1)$ and $(C(M), I_2)$ are biholomorphic.

\proof \ref{_cones_biho_Theorem_}. \endproof

\hfill

If $R_1, R_2$ commute,  \ref{_cones_biho_intro_Theorem_}
can be proven when $M$ is not compact, but we need
extra bounds on $R_1$ and $R_2$.
We make the precise statement in 
Section \ref{_cones_biholo_Section_}. 

\hfill

A version of \ref{_cones_biho_intro_Theorem_}
for commuting vector fields $R_1, R_2$
can be deduced from \cite[Corollary 2.15]{_ACL:stability_}.

\subsection{Isometries of Sasakian manifolds and their cones}
\label{_cones_intro_Subsection_}

The cones of CR equivalent Sasakian manifolds
are biholomorphic by \ref{_cones_biho_intro_Theorem_},
and symplectomorphic, because the underlying
contact manifolds are identified. 
However, they are not, generally speaking, 
isometric, even as Riemannian manifolds.

In the Appendix (\ref{_Sasakian_cones_isom_Corollary_}),
we prove that isometry of the 
Riemannian cones $C(S)$ and $C(S')$
implies isometry of $S$ and $S'$.
This part of the paper is of pure
metric geometry \`a la  Gromov and Alexandrov,
but it has applications useful to Sasakian geometry.
In this context we suggest a new proof of the 
classical Gallot theorem claiming that a
Riemannian cone is flat or has irreducible holonomy
(\ref{_Gallot_cone_Theorem_}).

Isometries of Sasakian manifolds
are well understood, due to Tanno
\cite{_Tanno_}.

\hfill

Let $S$ be a smooth manifold and
$\Xi=(\xi, B\subset TS, I\in \End(B))$
the data defining the Sasakian structure
as in \ref{_Sasakian_via_CR_Definition_}.
The metric $g$ induced by the Sasakian structure
can be expressed in terms
of the CR structure $(B,I)$ and the Reeb
field $\xi$ as follows: on $B$, $g$
is equal to the Levi form, and
$\xi$ is a vector field of length 1 
orthogonal to $B$. 

Recall that a Riemannian manifold $S$ is called 3-Sasakian
if its Riemannian cone $C(S)$ is equipped with a
hyperk\"ahler structure $(I,J,K)$ compatible with the metric,
such that the standard homothety preserves the complex
structures $I,J,K$.

\hfill

\proposition \label{_isome_Proposition_}
Let $(S,g)$ be a Riemannian manifold
 not locally isometric to a sphere of radius 1. 
Consider two Sasakian structures 
$\Xi=(\xi, B, I)$,
$\Xi'=(\xi', B', I')$,
with the same underlying metric $g$. Then one of the
following holds:

\begin{description}
\item[(i)] $\Xi=\Xi'$
\item[(ii)] $\Xi'= (-\xi, B, -I)$
\item[(iii)] $\Xi$ and $\Xi'$ are part of a 3-Sasakian structure.
\end{description}
\proof \cite[Lemma 8.1.17]{_Boyer_Galicki_}. \endproof

\hfill

When $S$ is compact,
\ref{_isome_Proposition_} follows from Berger's 
holonomy classification theorem. Recall that by
Gallot's theorem, the holonomy of $C(S)$
is either trivial or irreducible (\ref{_Gallot_cone_Theorem_}).
Since $C(S)$ is K\"ahler, Berger's classification
implies that its holonomy, if irreducible, is isomorphic to
$SU(n)$, $U(n)$ or $Sp(n)$. In the first two cases
the complex structure is unique up to a sign, hence the K\"ahler
structure on $C(S)$ is unique up to a replacement
of $I$ with $-I$. In the third case, we are 3-Sasakian.

\hfill

From \ref{_isome_Proposition_}, it is easy
to produce examples of Sasakian manifolds
which are CR equivalent but not isometric.
Indeed, suppose that the Sasakian structures
 $\Xi=(\xi, B, I)$ and $\Xi'=(\xi', B,I)$,
induce the same metric on $S$, but the cone is
not flat or hyperk\"ahler. 
Then \ref{_isome_Proposition_}
implies that $S$ admits a CR-holomorphic
isometry which takes $\xi$ to $\xi'$.
This is impossible, when the dynamics
of $\xi$ is different from the dynamics of $\xi'$,
for example when $\xi$ has compact orbits
and $\xi'$ not. The cleanest example is
probably obtained by setting $\xi'=2\xi$ when
$\xi$ has compact orbits of length $z\in \R$,
because in this case $\xi'$ has orbits
of length $\frac 1 2 z$. Alternatively, one may observe that 
$\xi'=2\xi$ forces $\eta'=\frac 12\eta$, and then, if $S$ is compact,  
$\Vol(g') = \frac{1}{2^{n+1}} \Vol(g)$, hence $(S,g)$ and $(S,g')$ 
are not isometric.


\section{Sasakian manifolds}


In this section we introduce Sasakian manifolds
and CR manifolds; everything here is known.
The basic reference is \cite{_Boyer_Galicki_}.

\hfill

\definition\label{_Sasakian_Definition_}
Let $(S,g)$ be a Riemannian manifold.
Its {\bf Riemannian cone} is $S\times \R^{>0}$
with the metric $v^2 g+ dv\otimes dv$, where $v$ is the
parameter on $\R^{>0}$. A {\bf Sasakian structure} on $S$
is a Riemannian metric $g$ on $S$ together with a K\"ahler
complex structure on its Riemannian cone, such that
the canonical homothety $(m, v) \mapsto (m, \lambda v)$ is holomorphic
for any $\lambda\in \R^{>0}$.

\subsection{Contact manifolds}
\label{_contact_Subsection_}

\remark\label{_contact_via_cone_Remark_}
The definition of Sasakian 
manifolds (\ref{_Sasakian_Definition_}) 
is similar to one of the definitions of a contact
manifold. Recall that one can define a contact structure
on $S$ as a symplectic structure on $S\times \R^{>0}$,
such that the map $(m, v) \mapsto (m, \lambda v)$
multiplies the symplectic form by a constant
(\cite[\S 6.4]{_OV_book_}). In particular, Sasakian
manifolds are contact. In fact, the Sasakian
geometry is related to contact geometry in precisely
the same way as the K\"ahler geometry is related
to the symplectic geometry.

\hfill

\definition\label{_contact_distribution_Definition_}
For a more common definition of
a contact manifold, consider a codimension
1 co-oriented sub-bundle $B\subset TS$, and let
$\Phi:\; \Lambda^2 B \to TS/B$
be its Frobenius form taking vector fields $x, y\in B$
to the image of their commutator $[x, y]$ in $TS/B$.
The pair $(S,B)$ is called {\bf contact} if the Frobenius
form is non-degenerate; in this case, $B$ is called
{\bf the contact distribution}.
Given a symplectic form $\omega$ on
$S\times \R^{>0}$, the contact distribution
is obtained as the symplectic orthogonal
to $\frac d {dv}$ intersected with $TS$.

\hfill

However, this definition calls for a serious caveat
emptor: there are two non-equivalent definitions
of the contact structure used in the same literature
side by side. A 1-form $\eta$ which vanishes
on $B\subset TS$ and trivializes $TS/B$
is called {\bf a contact form} of $(M, B)$.
Assume that $\dim_\R S=2n+1$.
Then $(d\eta)^n\wedge \eta$ is a volume form on $S$.
Conversely, given a 1-form $\eta$ for which $(d\eta)^n\wedge \eta$
is nowhere vanishing, the sub-bundle $B:= \ker \eta$
is a contact distribution. Sometimes people
define a contact manifold as a manifold
equipped with a contact form, sometimes
as a manifold equipped with a contact
form up to a conformal rescaling (this
is equivalent to \ref{_contact_distribution_Definition_}).
These two notions are {\em not equivalent}:
the contact form on $(M, B\subset TM)$
is not uniquely defined. This is a 
mess.

\hfill

\definition\label{_Reeb_Definition_}
Let $\eta\in \Lambda^1 S$ be a contact 1-form.
The {\bf Reeb field} of $(S,\eta)$ is a vector
field $\xi\in \ker d\eta$ which satisfies $i_\xi \eta =1$,
where $i_\xi$ denotes the contraction with $\xi$.

\hfill

\remark
Since $d\eta$ has rank $2n$, its kernel has rank 1, and
the Reeb field is uniquely determined by 
 $i_\xi \eta =1$.

\hfill

\remark\label{_contact_defined_by_Reeb_Remark_}
Fix a contact distribution $B\subset TS$ on a manifold.
By \eqref{_Reeb_fixes_eta_Equation_} below, 
the flow $e^{t\xi}$ associated with the Reeb field
preserves the contact distribution $B=\ker\eta$, that is,
the vector field $\xi$ acts by contactomorphisms.
Moreover, for each oriented
vector field $\xi$ acting by contactomorphisms 
and transversal to $B$ there exists a unique contact form
$\eta$ such that $\xi$ is its Reeb field
(\ref{_pseudoconvex_gives_Sasakian_}, Step 1).

\hfill

\remark
Let $(S, B)$ be a contact manifold,
and $C$ the space of positive vectors 
in the total space of the real line bundle 
$L= (TS/B)^*$. We identify $L$ with a sub-bundle
$L\subset T^*S$ consisting of 1-forms vanishing on $B$. 
We use $\pi:\; C \to S$ for the standard projection.
Let $(s, l)\in C$ be a point, with $s=\pi(s,l)$
being a point in the base $S$,
and $l$ a 1-form in $L\restrict s\subset T_s^*S$.
The space $C$ is equipped with a canonical 1-form $\theta$ which
takes $x\in T_{(s,l)}C$ to $\langle d\pi(x),l\rangle$.
It is not hard to see that $d\theta$ is symplectic
(the proof is the same as the proof of the symplectic
nature of the differential of the Hamilton 1-form
on the total space $\Tot(T^*S)$) of the bundle $T^*S$. A choice of a positive section 
$\eta$ of $L$ trivializes this bundle and identifies
$C$ with $S \times \R^{>0}$. This explains how the triple
$(S,B,\eta)$ corresponds to the symplectic
structure on $C(S)=S \times \R^{>0}$.

\subsection{CR manifolds}

\definition
 {\bf A CR structure} on a manifold
$S$ is a sub-bundle $B\subset TS$
together with an operator $I\in \End(B)$,
$I^2=-\Id_B$, such that its eigenbundle
$B^{1,0}:= \{ x\in B\otimes \C\ \ | \ \ I(x)=\1 x\}$
satisfies $[B^{1,0}, B^{1,0}] \subset B^{1,0}$.

\hfill

\remark
For any codimension 1 real submanifold
$S\subset M$ in a complex manifold $(M,I)$, the operator
$I$ defines a CR structure on
the codimension 1 sub-bundle $TS \cap I(TS)\subset TS$.
In particular, a Sasakian manifold is equipped with
a natural CR structure on its contact distribution, induced by the 
inclusion of $S$ as a level 1 slice in its cone $S\times \R^{>0}$.

\hfill

\remark
Clearly, the Reeb field of a Sasakian manifold
is equal to $I\left(v \frac d {dv}\right)\in T(S\times \{1\})$.
It is not hard to see that the Reeb field of a Sasakian manifold is 
Killing and CR-holomorphic, that is, the
corresponding diffeomorphism flow preserves
the CR structure on $S$.

\hfill

\definition
Let $B\subset TM$ be a codimension
1 sub-bundle equipped with a CR-type
complex structure operator $I\in \End(B)$.
Since $[B^{1,0}, B^{1,0}] \subset B^{1,0}$,
the Frobenius form $\Phi$ on $B$ is of Hodge type
(1,1).  In this
case the form $\Phi\in \Lambda^{1,1}(B^*)$
is called {\bf the Levi form} of the CR structure.
The CR-structure is called {\bf strictly
pseudoconvex} if $\Phi$ is Hermitian (that is,
positive definite).

\hfill

\remark
The CR structure associated with the
Sasakian structure is always strictly pseudoconvex
(\cite[Claim 3.3]{_OV:Sasaki_on_CR_}).

\hfill

The chief aim of the  present paper is to explain 
that the CR structure, together with a Reeb field,
uniquely determines the Sasakian structure. To state this
result, recall 
that a vector field is called {\bf CR-holomorphic}
if the corresponding diffeomorphism flow
preserves the CR-structure. The following theorem
was first proven in the compact case (compare also with 
\cite{_BGS:canonical_}); in the present
paper we give its proof in a general situation
(\ref{_pseudoconvex_gives_Sasakian_}).

\hfill

\theorem\label{_Sasakian_from_CR_Theorem_}
Let $(S, B,I)$ be a compact strictly pseudoconvex CR-manifold, and
$X\in TS$ a CR-holomorphic vector field everywhere
transversal to $B$. Then there exists a unique
Sasakian structure on $S$ with the Reeb field $\pm X$
inducing the CR structure $(B,I)$.

\proof 
\cite[Theorem 1.11, Theorem 5.1, Theorem 6.4]{_OV:Sasaki_on_CR_}. \endproof


\section{Sasakian
  manifolds and CR-ho\-lo\-mor\-phic vector fields}


The following construction allows one to
put a complex structure on a CR manifold 
$(M,B, I)$, when the CR distribution
$B\subset TM$ has even codimension.
We use it later to define the complex
structure on the cone over a CR manifold
admitting a transversal CR-holomorphic
vector field.

\hfill

\theorem\label{_CR_holom_for_complex_structures_Theorem_}
Let $(M, B,I\in \End B)$ be a CR-manifold,
with $\dim M - \rk B=2k$. Assume that $M$ is equipped
with $2k$ CR-holomorphic commuting
vector fields $X_1, ..., X_{2k}\in TM$,
in such a way that the images of $X_i$ in $TM/B$ 
trivialize this bundle.  Consider an almost complex
structure ${\goth I}$ on $M$ which agrees with $I$ on $B$
and satisfies ${\goth I}(X_{2i-1})= X_{2i}$,
${\goth I}(X_{2i})= -X_{2i-1}$. Then ${\goth I}$ is
integrable.

\hfill

\proof
Clearly, $T^{1,0}(M)= \Xi^{1,0}\oplus B^{1,0}$,
where $\Xi^{1,0}$ is the sub-bundle generated by 
$X_{2i-1} - \1 X_{2i}$, $i=1, ..., k$.
Since $X_i$ commute, we have $[\Xi^{1,0}, \Xi^{1,0}]\subset \Xi^{1,0}$.
Since $X_i$ are CR-holomorphic, a commutator
of $X_i$ with a section of $B^{1,0}$ belongs to $B^{1,0}$,
which implies  $[\Xi^{1,0}, B^{1,0}]\subset T^{1,0}(M)$.
Then ${\goth I}$ is integrable by Newlander-Nirenberg.
\endproof

\hfill

As a corollary, we obtain a local version of
\ref{_Sasakian_from_CR_Theorem_}. 
Recall that a co-oriented
CR-manifold $(M, B, I)$, $\codim B=1$,
is called {\bf strictly pseudoconvex} if
its Levi form is positive definite Hermitian.

\hfill

\theorem\label{_pseudoconvex_gives_Sasakian_}
Let $(M, B, I)$ be a strictly pseudoconvex CR-manifold
admitting a CR-holomorphic vector field $X$ 
which is transversal to $B$ and 
positive with respect to the co-orientation on
$(M,B)$. Then $M$ admits a unique Sasakian structure
inducing the CR structure $I$ on $B$ 
such that $X$ is its Reeb field.

\hfill

\pstep
Since $(M,B)$ is strictly pseudoconvex,
its Frobenius form is non-degenerate. 
Therefore, we may consider $B$ as a contact distribution
on $M$.
Let $\eta$ be the 1-form vanishing on $B$
and satisfying $i_X\eta=1$.
Since the diffeomorphism flow of $X$ preserves
$X$ and the contact distribution $B$, and $\eta$ is uniquely
determined by $B$ and $X$, we have $\Lie_X \eta=0$.
Then
\begin{equation}\label{_Reeb_fixes_eta_Equation_}
0=\Lie_X \eta= i_X(d\eta) + d(i_X\eta) = i_X(d\eta)
\end{equation}
by Cartan's formula.
Clearly, \eqref{_Reeb_fixes_eta_Equation_}
implies that $X$ is the Reeb field of
$\eta$, regarded as a contact form on $(M,B)$. 

\hfill

{\bf Step 2:} 
Consider the cone $C(M)=M\times \R^{>0}$ 
with its symplectic structure. Let $v$ denote the
parameter on $\R^{>0}$. We put an almost
complex structure ${\cal I}$ on $C(M)$ as follows: 
${\cal I}(X)=-v \frac d{dv}$, and ${\cal I}\restrict B= I$.
Since the vector fields $X$ and $v \frac d{dv}$
commute and are CR-holomorphic, this almost complex
structure is integrable
(\ref{_CR_holom_for_complex_structures_Theorem_}).
Since $(M, B, \eta)$ is contact, its cone $C(M)$ is equipped
with the standard symplectic form $\omega$.
This form is ${\cal I}$-invariant
because it is of type (1,1) on $B$, and the spaces
$\langle X, v \frac d{dv}\rangle$ and $B$ are
symplectic orthogonal. Therefore, $(C(M),{\cal I},\omega)$ is
K\"ahler. We defined Sasakian manifolds as
contact manifolds which admit a compatible
invariant complex structure on their Riemannian
cones, hence $M$ is actually Sasakian.

\hfill

{\bf Step 3:}
The uniqueness of this structure is clear, because the
K\"ahler structure is determined by the symplectic
structure and the complex structure. The
symplectic structure on $C(S)$ is determined by
the contact distribution and the Reeb field
(\ref{_contact_defined_by_Reeb_Remark_}). 
The complex structure ${\cal I}$ on $C(S)$ is uniquely
determined because ${\cal I} \restrict B=I$,
and ${\cal I}(X)= -v \frac d {dv}$.
\endproof

\hfill

\remark\label{_complex_str_on_cone_Remark_}
Let $(M,B,I)$ be a strictly pseudoconvex CR manifold, and
$R$ a transversal CR-holomorphic vector field.
Then $M$ is Sasakian (\ref{_pseudoconvex_gives_Sasakian_})
and its cone $C(M)$ admits a natural complex 
structure ${\cal I}_1$. 
From the proof of \ref{_pseudoconvex_gives_Sasakian_},
we obtain the following construction of the complex
structure on $C(M)$. Take the CR-structure $(B_0,I_0)$ on
$C(M)=M\times \R^{>0}$, obtained by taking vectors
tangent to the submanifold $M\times \{v\}\subset C(M)$ 
which are contained in $B\subset TM\times \{v\}$.
Let $X_1:=R$ and $X_2:= -v\frac {d}{dv}$, where $v$
is the parameter in $R^{>0}$. Clearly, $X_1$ and $X_2$
are CR-holomorphic and satisfy the assumptions of 
\ref{_CR_holom_for_complex_structures_Theorem_}.
Using this theorem, we define a complex structure ${\cal  I}_2$
on $C(M)$. Then ${\cal  I}_2={\cal  I}_1$.


\section{Cones of Sasakian manifolds with the same CR
  structures}
\label{_cones_biholo_Section_}


In this section we prove that the cones of Sasakian
manifolds with the same underlying CR manifold $M$ are biholomorphic.

\hfill

\theorem\label{_cones_biho_Theorem_}
Let $(M,B,I)$ be a strictly pseudoconvex CR manifold, and
$R_1$, $R_2$ vector fields which are transversal to $B$,
positively oriented 
and CR-holomorphic. Consider the corresponding Sasakian
structures on $M$, and let $I_1, I_2$ be the complex structure
operators on its Riemannian cone $C(M)$. Consider the vector field 
$Z_0\in B$, obtained by projecting $R_1$
to $B$ along $R_2$, and a function 
 $a:= \frac{R_1-Z_0}{R_2}$, which is well 
defined because $R_1-Z_0$ is collinear to 
the nowhere vanishing vector field $R_2$.\footnote{This function
is positive, because $R_1-Z_0$ is transversal to $B$ and oriented.}
Assume that one of the following 
assumptions holds: 
\begin{description}
\item[(i)] $R_1$ commutes with $R_2$,
the vector field $I(Z_0)\in B$ is complete, 
and there exist positive constants $C_1, C_2\in \R$
such that $C_1 < a < C_2$.
\item[(ii)] $M$ is compact.
\end{description}
Then the complex manifolds
$(C(M), I_1)$ and $(C(M), I_2)$ are biholomorphic.

\hfill

\ref{_cones_biho_Theorem_} (i) is proved 
in Subsection \ref{_commuting_Reeb_Subsection_} 
and \ref{_cones_biho_Theorem_} (ii) in 
Subsection \ref{_reduce_to_commu_Subsection_}.

\subsection{The case of commuting Reeb fields}
\label{_commuting_Reeb_Subsection_}

By \ref{_complex_str_on_cone_Remark_},
the complex structure on a cone over a Sasakian manifold
can be obtained using the construction given in 
\ref{_CR_holom_for_complex_structures_Theorem_}.
Therefore, the following proposition proves 
\ref{_cones_biho_Theorem_} (i).

\hfill

\proposition
Let $(S, B,I)$ be a strictly pseudoconvex CR manifold,
and $R_1, R_2$ CR-holomorphic vector fields, transversal to $B$
everywhere and co-oriented. Consider the CR structure $(B_0,I_0)$ on $C(S)= S\times \R^{>0}$
with $B_0\subset TC(S)= TS\oplus \R$ identified with $(B,0)$
and with $I_0$ the same complex structure operator as on $B$.
Let $v$ denote the parameter in $\R^{>0}$.
Take the complex structures $I_1, I_2$ on $C(S)$
obtained as in \ref{_CR_holom_for_complex_structures_Theorem_}, with $I_1(R_1)=-v \frac {d}{dv}$, 
$I_2(R_2)=-v \frac {d}{dv}$, and equal to $I_0$ on $B_0$.\footnote{Note that each $R_i$ commutes with  the radial vector field $v \frac {d}{dv}$, which is also CR-holomorphic with respect to $B_0$. This is what allows
one to apply \ref{_CR_holom_for_complex_structures_Theorem_}.}
Denote by $Z_0$ the projection of $R_1$ to $B\subset TS$
along $R_2$. Assume that $[R_1, R_2]=0$, the function
$a:= \frac{R_1-Z_0}{R_2}$ satisfies $C_1 < a < C_2$ for some
positive numbers $C_1, C_2\in \R$,
 and the vector field 
$I(Z_0)\in TS$ is complete. Then the complex manifolds 
$(C(S), I_1)$ and $(C(S), I_2)$ are biholomorphic.

\hfill

\pstep 
Let  $u:= \log v$.
We shall construct a diffeomorphism $\Phi:\; C(S) \to C(S)$
which takes $\frac d {du} = -I_1(R_1)$ 
to $-I_2(R_1)$ and satisfies $\Phi_*(I_0Y)=I_2(\Phi_*(Y))$
for any $Y\in B_0$. Since $\Phi_*(I_1(A))= I_2(\Phi_*(A))$
holds for any $A\in B_0$ and for a vector field $A=R_1$
transversal to $B_0$, it holds for any vector field
in $TC(S)$. Then $\Phi:\; 
(C(S), I_1)\to (C(S), I_2)$ is a biholomorphism. 
It remains to produce such a diffeomorphism 
$\Phi$.

\hfill

{\bf Step 2:}
Denote by $Z$ the vector field $-I_2(R_1)\in TC(S)$.
We identify $C(S)$ with $S\times \R$ using
the logarithmic parametrization, with $u=\log v$
the parameter on $\R$.
Let $(x, u)\in C(S) = S\times \R$,
and let $\Phi(x,u):= e^{u Z} {\cal T}_{-u}= e^{uZ}(x,0)$,
where ${\cal T}_t(x, u)= (x, u+t)$ denotes the
translation along the generator of the cylinder $S\times \R$. 
First, we show that $\Phi$
is well defined. By definition,
$\Phi$ takes  a point $(x, u)$ to 
$e^{uZ}(x,0)$, hence this would follow
if we prove that $Z$ is complete.

Decompose $R_1$ as $R_1= a R_2+Z_0$. Then 
$-Z=I_2(R_1)=I(Z_0)+ a \frac d {du}$.
Since  $a \frac d {du}$ has bounded coefficients,
this vector field is complete.
To see that the sum $-Z=I(Z_0)+ a \frac d {du}$ is also
complete\footnote{In general, on a non-compact 
manifold, the sum of two complete vector fields might not
be complete. For instance, on $\R^2$, the vector fields
$X=y^2 \frac d{dx}$ and $Y=x^2 \frac d{dy}$ are complete,
but their sum is not.}, we notice that $I(Z_0)$ is
constant in the $u$-direction, which implies 
$\pi(e^{t Z}(x, 0))= e^{tI(Z_0)}(x)$, where $\pi:\; C(S)\to S$
denotes the projection map. Since $I(Z_0)$ is complete,
$\pi(e^{t Z}(x, 0))=e^{tI(Z_0)}(x)$ is continuous and well 
defined for all $t$. 

Let $\sigma:\; C(S)\to \R$ denote the other projection.
Since $a$ is bounded, $\sigma(e^{t Z}(x, 0))$
stays bounded for finite $t$, hence the map
\[ t\mapsto (\pi(e^{t Z}(x, 0)), \sigma(e^{t Z}(x, 0)))= e^{t Z}(x, 0)
\]
is well defined and continuous for all $t$. This implies
that $Z$ is complete.

\hfill

{\bf Step 3:} In Step 2, we have defined $\Phi$; 
in this step, we show that it is 
bijective.\footnote{This argument was used
in \cite{_OV:shells_}  to construct an LCK potential
on a Hopf manifold.}
This is the only step where we need
the bound $C_1 < a$. 
Since $-Z=I_2(R_1)$, the coefficient $a$ of the $\frac d {du}$-component
of $-Z$ is positive. Therefore, the function 
$t \to \sigma (e^{tZ})$ is monotonous. Since 
$a= \frac d{dt} \sigma (e^{tZ})$ is bounded from 
below by $C_1>0$, this function
is actually bijective. Therefore, each trajectory
of the vector field $Z$ intersects the set
$S \times \{u\}$ exactly once, for each $u\in \R$.
Therefore, for each $(x, u) \in C(S)=S\times \R$, there exists 
a unique point $(x', 0)$ on the same trajectory of $Z$.
Then $(x, u)= e^{u'Z} (x', 0)$, for some $u'\in \R$
which is uniquely defined by $(x, u)$. This implies
that $\Phi(x', u')=(x, u)$, and the map $\Phi$ is bijective.

\hfill

{\bf Step 4:} 
It remains to show that $\Phi$ 
takes $\frac d {du} = -I_1(R_1)$ 
to $-I_2(R_1)=Z$ and satisfies $\Phi_*(I_0Y)=I_2(\Phi_*(Y))$
for any $Y\in B_0$. 
The first assertion is clear because
$\frac d{du}(e^{uZ})|_{u=t}=Z$, and
$\Phi(x, s)= e^{s Z}(x,0)$.
To prove the second assertion, 
we start by noting that $R_1$
is holomorphic with respect to
$I_2$. Indeed, $[R_1,R_2]=0$, $R_1$ preserves
the CR structure, and the complex structure $I_2$
is defined in terms of $R_2$ and the CR-structure,
which implies that $\Lie_{R_1}I_2=0$.
On the other hand,
$\Phi$ restricted to $(S\times \{s\})$ is equal
to $e^{s Z}{\cal T}_{-s}$, and $-Z=I_2(R_1)$ is an $I_2$-holomorphic
vector field, which implies that for any 
$Y\in T(S\times \{s\})\cap B_0$ we have
\[ 
\Phi_*(I_0(Y))= \Phi_*(I_2(Y))= (e^{s Z})_*(I_2(Y))=
I_2((e^{s Z})_*(Y))= I_2(\Phi_*(Y)). \ \endproof
\]

\subsection{Reducing the general case to commuting Reeb fields}
\label{_reduce_to_commu_Subsection_}

%
%
%
%

{\bf Proof of \ref{_cones_biho_Theorem_} (ii), step 1:}
Let $\gamma$ be a CR automorphism of a Sasakian manifold $M$
taking the Reeb field $R_1$ to $R_2\in TM$.
From \ref{_complex_str_on_cone_Remark_},
we obtain that $\gamma$ takes the complex structure
$I_1$ to $I_2$, where $I_i$ is the complex structure on
$C(M)$ associated with the Sasakian structure 
built from $R_i$ as in \ref{_pseudoconvex_gives_Sasakian_}.

\hfill

{\bf Step 2:}
To prove \ref{_cones_biho_Theorem_} (ii),
it is sufficient to construct a CR automorphism of the manifold $M$
taking the Reeb field $R_1$ to a vector field
commuting with $R_2$ and apply
\ref{_cones_biho_Theorem_} (i). 
As shown by Tanaka
(\cite[Theorem 5]{_Tanaka:1962_}), the group $G$ of CR 
automorphisms of $M$ is a Lie group.
By \cite[Theorem IV.1.6]{_Brock_Dieck_}
maximal tori in compact Lie groups are conjugate,
and by \cite[Chapter XV, Theorem 3.1]{_Hochschild:Lie_}
maximal compact subgroups in connected Lie groups are conjugate.
This implies that all maximal tori in $G$ are conjugate.

To prove \ref{_cones_biho_Theorem_} (ii),
it suffices to show that the  one-parametric subgroups $e^{tR_1}$, 
$e^{tR_2}$ are contained in maximal tori $K_1, K_2$.
Indeed, suppose that $e^{tR_i}\in K_i$.
Since the maximal tori in $G$
are conjugate, there exists an automorphism
$\gamma\in G$ which takes $K_1$ to $K_2$.
Therefore, $\gamma$ takes $R_1$ to a vector field
commuting with $R_2$, hence the corresponding
complex structures on $C(M)$ are biholomorphic by
\ref{_cones_biho_Theorem_} (i).

\hfill

{\bf Step 3:}
An element of a  Lie group $G$ is
contained in a maximal torus if and only
if it is contained in a compact subgroup of $G$.
By Step 2, \ref{_cones_biho_Theorem_} (ii)
would follow if we prove that the one-parametric
subgroups $e^{tR_1}$ and $e^{tR_2}$ are 
contained in compact subgroups.
However, $e^{tR_i}$ preserves the Sasakian
metric associated with $R_i$ on $M$,
hence its closure in $\Diff(M)$ (and hence in $G$)
is compact. \endproof


\section{Appendix: cones over metric spaces}


In this section we define metric cones over metric spaces
and apply this construction to Sasakian geometry. We follow
\cite{_BBI_}. The cone construction, which can be
defined abstractly, takes a metric
space to a metric space. We also define the
reverse construction, ``the space of geodesic directions''.
These metric geometry constructions
 allow us to show that Sasakian manifolds
with isometric Riemannian cones are isometric.

Throughout this section, all metric spaces
are equipped with the path metric,
that is, the distance between two points
is the infimum of the length of continuous paths
connecting these two points.

\subsection{The cone and the space of directions}

Here we give some definitions related to 
metric cones, omitting all the proofs,
which are found in \cite{_BBI_}.

\hfill

\definition
{\bf A minimising geodesic} in a metric space $(M,d)$
is an isometric embedding $\gamma:\; [a,b] \to M$,
where $[a, b]\subset \R$ is the interval with
the standard metric. Since $d(\gamma(x),\gamma(y))=|x-y|$,
a geodesic is a path of smallest length connecting
$\gamma(x)$ to $\gamma(y)$. {\bf A geodesic}
is a path $\gamma:\; [a,b] \to M$ which is
locally a minimising geodesic. Any two points in
a locally compact, complete path metric space 
are connected by a minimising geodesic,
as follows from the Cohn-Vossen proof of Hopf-Rinow 
theorem (\cite{_BBI_}).

\hfill

\definition
Let $(X,d)$ be a metric space.
Consider the topological space $C(X)$ 
with the quotient topology, obtained from  
$X\times [0,\infty[$, by gluing $X\times\{0\}$
into a single point, called {\bf the origin},
or {\bf the apex}.  
For points $x, y\in X$ such that $d(x,y) < \pi$,
define {\bf the distance function}
 $d_C:\; C(X)\times C(X)\arrow \R^{>0}$ as
\[d_C(p,q)= \sqrt{t^2+s^2 -2ts\cos(d(x,y))},
\]
where $p=(x,t), q=(y,s)$.
When $d(x,y) \geq \pi$, define $d_C(p,q):= t+s$.

\hfill

\remark
By \cite[Lemma 3.6.15]{_BBI_},
the function $d_C$ defines a path metric on $C(X)$.
We call this metric
{\bf the cone metric}, and the metric
space $(C(X), d_C)$ is called {\bf the metric cone.}

\hfill

\remark
This definition has the following geometric meaning.
Let $\gamma:\; [0, d(x, y)] \arrow X$ be a minimising geodesic
connecting $x$ to $y\in X$, where $d(x,y) \leq \pi$. 
Draw an arc $A$ of the
same length in a unit circle in $\R^2$. 
Its cone $C(A)$ is a sector in $\R^2$, obtained 
as a (Euclidean) cone over $A$.  We define the distance in
$C(A)$ in such a way that the embedding to $\R^2$
is an isometry. As follows from 
\cite[\S 3.1, Example 3.3, p. 13]{_Zhang:Intro_},
the metric cone construction applied to
a Riemannian manifold $(X, g)$ produces its 
Riemannian cone $(X \times \R^{>0}, t^2 g+ dt\otimes dt)$,
completed at the origin by adding one point.

\hfill

We are going to define the space
of geodesic directions which reverses the cone construction:
the space of geodesic directions of  $C(X)$ is $X$ if
$\diam(X) < \pi$.

\hfill

\definition
Let $a, b, c$ be points in a metric space $(M, d)$.
{\bf A comparison triangle}
$\triangle(\bar a,\bar b,\bar c)$ is a triangle in $\R^2$,
with vertices $\bar a, \bar b, \bar c$, and side lengths
$|\bar a, \bar b| = d(a,b)$, $|\bar a, \bar c| = d(a,c)$,
$|\bar b, \bar c| = d(b,c)$.  This triangle
exists, and is uniquely determined, up to an isometry
(the existence follows from the triangle inequality). The angle 
$\measuredangle(\bar a, \bar b, \bar c)\in [0, \pi]$
in the triangle $\bar a, \bar b, \bar c$ is denoted
$\theta(a, b, c)$; it is called {\bf the comparison
angle}. 

\hfill

\definition
Let  $\gamma_1:\; [0,a]\arrow M$, $\gamma_2:\; [0,b]\arrow M$
be two paths in a metric space $M$, with $\gamma_1(0)=\gamma_2(0)=p$.
{\bf The angle} between the paths $\gamma_1, \gamma_2$
is the number
\[
\measuredangle(\gamma_1, p, \gamma_2):=
\lim_{t,s\rightarrow 0} \theta(\gamma_1(t), p, \gamma_2(s)),
\]
if the limit is defined (otherwise, we say that the angle
does not exist). The {\bf upper angle}
is 
\[
 \measuredangle_{\sup}(\gamma_1, p, \gamma_2):=
\operatorname{{\lim\sup}}\limits_{t,s\rightarrow 0} 
\theta(\gamma_1(t), p, \gamma_2(s)).
\]

\remark
The angle between smooth paths in
a Riemannian manifold is equal to the angle between their
tangents.

\hfill

\theorem\label{_triangle_for_upper_Theorem_}
Let $\gamma_i:\; [0,a]\arrow M$, $i=1,2,3$ be paths in 
a metric space $M$, $\gamma_i(0)=p$.
Then the following version of the triangle inequality holds:
\[\measuredangle_{\sup}(\gamma_1, p, \gamma_2) + 
   \measuredangle_{\sup}(\gamma_2, p, \gamma_3) \geq 
   \measuredangle_{\sup}(\gamma_1, p, \gamma_3).\ \ \ \ \endproof
\]

\hfill

\definition
We say that a path 
$\gamma:\; [0,a]\arrow M$ {\bf has a direction}
if the angle $\measuredangle(\gamma, \gamma(0),\gamma)$
exists and vanishes. The paths $\alpha, \beta:\;  [0,a]\arrow M$,
$\alpha(0)=\beta(0)=p$ {\bf have the same direction}
if $\measuredangle_{\sup}(\alpha, p,\beta)=0$.

\hfill

\example A minimising geodesic $\gamma:\; [0,a]\arrow M$
has a direction. Indeed, for any reals $t_2 > t_1 >0$,
we have $d(\gamma(0), \gamma(t_2)) = d(\gamma(0), \gamma(t_1))
+ d(\gamma(t_1), \gamma(t_2))$, hence all sides of the
corresponding comparison triangle are collinear. 
This gives $\measuredangle(\gamma(t_1),\gamma(0), \gamma(t_2))=0$.

\hfill

\remark 
Given two paths $\alpha, \beta:\;  [0,a]\arrow M$,
$\alpha(0)=\beta(0)=p$ which have a direction,
we write $\alpha\sim \beta$ if $\measuredangle_{\sup}(\alpha, p,\beta)=0$.
The triangle inequality for upper angles (\ref{_triangle_for_upper_Theorem_}),
implies that $\sim$ defines an equivalence relation.

\hfill

\definition
{\bf The space of directions} $L_b(M)$ at $b\in M$
is the set of $\sim$-equivalence classes of 
paths $\gamma:\; [0,a]\arrow M$, $\gamma(0)=b$
which have directions. {\bf The 
space of  geodesic directions} $L_b^*(M)$ is the set of all
$\gamma\in L_b(M)$ represented by geodesic
paths (that is, isometric maps from 
an interval) starting from $b$.
 
\hfill

\claim 
The function $\alpha, \beta \mapsto 
\measuredangle_{\sup}(\alpha, p,\beta)$
defines a metric on the space
of directions.

\noindent\proof Follows from \ref{_triangle_for_upper_Theorem_}.
\endproof

\hfill

\example\label{_directions_in_Riem_Example_}
Let $M$ be a Riemannian manifold. Then
the space of (geodesic) directions at $p\in M$
is canonically isometric to the unit tangent sphere
in $T_p M$.

\hfill

\proposition
Let $X$ be a Riemannian manifold, 
and $p\in C(X)$ the origin in its metric cone.
Then the space $L^*_p(C(X))$ of geodesic directions at $p\in C(X)$
is in bijective correspondence with $X$.
Moreover, the angle between geodesic directions $\gamma_x, \gamma_y
\in L^*_p(C(X))$  which corresponds
to $x, y\in X$ is equal to $\min (d(x, y), \pi)$.

\hfill

\proof
The geodesics starting from $p\in C(X)$
bijectively correspond to maps
$\gamma_m(t):=(m,t)$, as explained in
the proof of \cite[Theorem 3.6.17]{_BBI_}.
The angle between geodesics $\gamma_m$, $\gamma_{m'}$ starting
from $p$ is equal 
$\min (d(m, m'), \pi)$  by \cite[Lemma 3.6.15]{_BBI_}.
\endproof

\hfill

\remark
Let $X$ be a Riemannian manifold.
Its Riemannian cone coincides, as a metric space, with
its metric cone without the origin. Therefore
the following proposition can be applied
to Riemannian cones instead of metric cones.

\hfill

\proposition\label{_cones_isometry_Proposition_}
Let $X$, $X'$ be complete Riemannian manifolds,
and $C(X), C(X')$ their metric cones.
Then $C(X)$ is isometric to $C(X')$
if and only if $X$ is isometric to 
$X'$.\footnote{By Meyers-Steenrod theorem 
\cite{_Myers_Steenrod_},
any bijective isometry of Riemannian manifolds is
differentiable, hence it induces an
isomorphism of Riemannian manifolds.}
Moreover, $C(X)$ is a Riemannian manifold
if and only if $X$ is isometric
to a sphere of radius 1.

\hfill

\proof
If $C(X)$ is a Riemannian manifold,
$X$ is a sphere of radius 1, by 
\ref{_directions_in_Riem_Example_}. 
This proves \ref{_cones_isometry_Proposition_}
in this particular case. If $C(X)$
has a singular point, the isometry
$\mu:\; C(X)\to C(X')$ preserves the origin,
which is the unique singular point.
Therefore, $\mu$ induces a local isometry on their
geodesic direction spaces, which are locally
identified, as metric spaces, with $X$ and $X'$. A local isometry
of path metric is actually a global isometry.
\endproof

\subsection{Applications to differential geometry}

As the first application of
\ref{_cones_isometry_Proposition_}
we sketch a proof of the following classical theorem, due to
S. Gallot (\cite[Proposition 3.1]{_Gallot_}).

\hfill

\theorem\label{_Gallot_cone_Theorem_}
The Riemannian cone of a complete Riemannian manifold $X$
has irreducible local holonomy, unless $X$ is locally isometric
to a sphere of radius 1.

\hfill

{\bf Sketch of the proof:}
Since the local holonomy is preserved 
by coverings, we can always replace $X$
by its universal covering. Therefore, $X$
can be assumed simply connected.

The metric cone $C(X)$ is by construction
obtained as the metric completion of the Riemannian 
cone $C_0(X)$. Moreover, $C(X)$ is obtained by adding the 
origin to $C_0(X)$. If the local holonomy of $C_0(X)$ is
reducible, then $C_0(X)$ is locally isometric 
to a product of Riemannian manifolds 
by de Rham theorem. If, in addition, the local holonomy
is non-trivial, de Rham theorem
produces two (or more) totally geodesic 
foliations on $C_0(X)$. Since the Riemann distance between the leaves
of each of these foliations stays constant, 
the group of local isometries of $C_0(X)$ (and hence, $C(X)$) 
acts on $C(X)$ without fixed points.
Therefore, the completion of $C_0(X)$ cannot have a 
single singular point: if one leaf has a singular
completion, the other leaves, isometric to this
one, also have singular points in their completions.
This implies that $C(X)$ is smooth, and
then \ref{_cones_isometry_Proposition_} 
shows that $X$ is isometric to a unit sphere.
\endproof

\hfill

In the present paper we use another application
of \ref{_cones_isometry_Proposition_}.

\hfill

\corollary\label{_Sasakian_cones_isom_Corollary_}
Let $S, S'$ be two compact Sasakian manifolds
such that their Riemannian cones are isometric.
Then $S, S'$ are isometric as Riemannian manifolds.
\endproof

\hfill

\remark\label{_cones_not_isometric_Remark_}
Note that for CR-isomorphic Sasakian manifolds
$S$ and $S'$, the cones $C(S), C(S')$, considered
as K\"ahler manifolds, are biholomorphic (\ref{_cones_biho_Theorem_})
and at the same time symplectically diffeomorphic 
(Subsection \ref{_contact_Subsection_}), but
{\em not} necessarily isometric (Subsection \ref{_cones_intro_Subsection_}).

\hfill

\noindent{\bf Acknowledgements:}
We are grateful to Claude Opus 5.5 Medium
for several interesting discussions and suggestions,
and to the free versions of ChatGPT, Gemini, DeepSeek, Libgen and Sci-Hub
for their help in finding references.
Many thanks to Vestislav Apostolov for 
his interest and reference.

\hfill

\phantomsection 

\hfill

{\scriptsize

\noindent 
{\sc Liviu Ornea\\
{\sc University of Bucharest, Faculty of Mathematics and Informatics, \\14
Academiei str., 70109 Bucharest, Romania}, \\
also:\\
{\sc Institute of Mathematics ``Simion Stoilow" of the Romanian
Academy\\
21, Calea Grivitei Str.
010702-Bucharest, Romania}\\
{\tt lornea@fmi.unibuc.ro,   liviu.ornea@imar.ro}}

\hfill

\noindent
{\sc Misha Verbitsky \\
{\tt verbit2000@gmail.com}}}

\end{document}